\documentclass[11pt]{article}
\usepackage[OT1]{fontenc}
\usepackage[utf8]{inputenc}
\usepackage{mathtools}
\usepackage{url}
\usepackage{amsmath}
\usepackage{amsthm}
\usepackage{amssymb}

\makeatletter
\theoremstyle{plain}
\newtheorem{thm}{\protect\theoremname}[section]
\theoremstyle{plain}
\newtheorem{lem}[thm]{\protect\lemmaname}
\theoremstyle{plain}
\newtheorem{prop}[thm]{\protect\propositionname}

\@ifundefined{date}{}{\date{}}
\usepackage{fullpage}

\AtBeginDocument{

}

\makeatother

\providecommand{\lemmaname}{Lemma}
\providecommand{\propositionname}{Proposition}
\providecommand{\theoremname}{Theorem}

\newcommand{\oo}{\mathbf{1}}
\newcommand{\RR}{\mathbb{R}}
\newcommand{\CC}{\mathbb{C}}
\renewcommand{\SS}{\mathbb{S}}
\renewcommand{\dh}{d_{\mathbb{H}}}
\newcommand{\dd}{\,\mathrm{d}}
\newcommand{\PP}{\mathbb{\mathcal{P}}}

\newcommand{\VV}{\overline{V}}

\DeclareMathOperator{\tr}{Tr}
\let\div\relax
\DeclareMathOperator{\div}{div}
\DeclareMathOperator{\arcosh}{arcosh}
\DeclareMathOperator{\inte}{int}

\newcommand{\nn}[1]{\left\Vert #1\right\Vert}

\begin{document}

\title{The weighted Santaló inequality via hyperbolic contractions}
\author{Liran Rotem\thanks{Technion -- Israel Institute of Technology, Faculty of Mathematics,\protect \\
Technion City, Haifa 3200003, Israel; E-mail: \protect\url{lrotem@technion.ac.il}}}
\maketitle
\begin{abstract}
We prove a weighted version of the Blaschke-Santaló inequality, resolving
a conjecture of Cordero-Erausquin: For every symmetric convex body
$K\subseteq\RR^{n}$ and every even log-concave measure $\mu$, we
have 
\[
\mu(K)\cdot\mu(K^{\circ})\le\mu(B)^{2},
\]
 where $B$ denotes the unit Euclidean ball. In fact, we prove a family
of functional inequalities interpolating between this geometric statement
and a weighted functional Santaló inequality due to Klartag. Surprisingly,
the main tool needed for the proof is a hyperbolic variant of the
Caffarelli contraction principle, which we prove by adapting a known
proof of Kim and Milman. 
\end{abstract}

\section{Introduction}\label{sec:introduction}

By a convex body in $\RR^{n}$ we mean a compact convex set $K\subseteq\RR^{n}$
with non-empty interior. We say that $K$ is symmetric if $K=-K$.
When $K$ is symmetric its polar body, 
\[
K^{\circ}=\left\{ y\in\RR^{n}:\ \left\langle x,y\right\rangle \le1\text{ for all }x\in K\right\} ,
\]
 is also a symmetric convex body. A Borel measure $\mu$ on $\RR^{n}$
is called log-concave if $\frac{\dd\mu}{\dd x}=e^{-V}$, where $V:\RR^{n}\to(-\infty,\infty]$
is a convex function. The first main result of this paper is the following
theorem.
\begin{thm}
\label{thm:main-santalo}For every symmetric convex body $K\subseteq\RR^{n}$
and every even log-concave measure $\mu$, we have 
\begin{equation}
\mu(K)\cdot\mu(K^{\circ})\le\mu(B)^{2},\label{eq:weighted-santalo}
\end{equation}
 where $B$ denotes the unit Euclidean ball. 
\end{thm}

When $\mu$ is the Lebesgue measure itself, the inequality (\ref{eq:weighted-santalo})
is known as the Blaschke--Santaló inequality. Blaschke proved the
inequality in dimensions two and three in 1917 (see \cite{BlaschkeUber1917}),
and Santaló proved it in all dimensions (\cite{SantaloAffine1949}).
For a general convex body $K$ which is not symmetric, let $s(K)$
be the unique point $\ensuremath{z\in\inte K}$ minimizing $\lvert(K-z)^{\circ}\rvert$.
The inequality then reads

\[
|K|\cdot\bigl|(K-s(K))^{\circ}\bigr|\le|B|^{2}.
\]

Equality holds precisely for ellipsoids, as was shown by Saint Raymond
in the symmetric case (\cite{Saint-RaymondVolume1981}) and by Petty
(\cite{PettyAffine1985}) in the general case. Meyer and Pajor (\cite{MeyerPajorBlaschkeSantalo1990})
later gave an alternative proof using Steiner symmetrizations.

For a general even and log-concave measure $\mu$, Theorem \ref{thm:main-santalo}
settles a major conjecture in convex geometry. The question was posed
by Cordero-Erausquin (\cite{Cordero-ErausquinSantalos2002}), who
proved that a complex analogue of (\ref{eq:weighted-santalo}) holds
in $\CC^{n}$, and observed that the method of Meyer and Pajor gives
(\ref{eq:weighted-santalo}) for the standard Gaussian measure on
$\RR^{n}$. Fradelizi and Meyer \cite{FradeliziMeyerFunctional2007}
proved (\ref{eq:weighted-santalo}) when $\mu$ is rotation invariant
and $K$ is any symmetric convex body, and also when both $\mu$ and
$K$ are unconditional with respect to the same orthonormal basis.
Fradelizi, Meyer and Zvavitch (\cite{FradeliziEtAlVolume2023}) subsequently
showed that if $\ensuremath{\mu}$ is unconditional, then (\ref{eq:weighted-santalo})
holds for every symmetric convex body $K$. Milman and Yehudayoff
(\cite{MilmanYehudayoffBlaschke2024}) gave a detailed account of
the symmetrization argument proving the same. 

Klartag (\cite{KlartagMarginals2007}) proved a functional version
of Theorem \ref{thm:main-santalo} which is extremely relevant for
us. His result may be stated as follows:
\begin{thm}[Klartag \cite{KlartagMarginals2007}]
 \label{thm:func-lc}Let $f,g:\RR^{n}\to[0,\infty)$ be even measurable
functions, and assume that for all $x,y\in\RR^{n}$ we have 
\begin{equation}
f(x)g(y)\le e^{-\left\langle x,y\right\rangle }.\label{eq:lc-cond}
\end{equation}
 Let $\mu$ be an even log-concave measure on $\RR^{n}$. Then 
\begin{equation}
\int f\dd\mu\cdot\int g\dd\mu\le\left(\int e^{-\frac{\left|x\right|^{2}}{2}}\dd\mu\right)^{2}.\label{eq:lc-conclusion}
\end{equation}
 
\end{thm}

According to \cite{KlartagMarginals2007}, the same result was independently
discovered by Barthe and Cordero-Erausquin. The original formulation
of Theorem \ref{thm:func-lc} in \cite{KlartagMarginals2007} is in
terms often used to study log-concave functions: There we take $f=e^{-\phi}$
where $\phi:\RR^{n}\to(-\infty,\infty]$ is even, and $g=e^{-\phi^{\ast}}$
where 
\[
\phi^{\ast}(y)=\sup_{x\in\RR^{n}}\left[\left\langle x,y\right\rangle -\phi(x)\right]
\]
 denotes the Legendre transform. Clearly this pair of functions satisfies
(\ref{eq:lc-cond}). This convention is often useful because it allows
an easy reduction to $\phi$ being a convex function, but for us it
will be more convenient to work with our formulation. 

When $\mu$ is the Lebesgue measure, Theorem \ref{thm:func-lc} is
known as the functional Santaló inequality. It was proved by Ball
(\cite{BallIsoperimetric1986}) in the even case we are considering
here. Artstein-Avidan, Klartag and Milman (\cite{Artstein-AvidanEtAlSantalo2004})
proved an extension of this result for non-even functions, and Fradelizi
and Meyer (\cite{FradeliziMeyerFunctional2007}) proved a more general
functional inequality that implies this form. As we will soon see,
both papers are relevant to us. 

Usually in convex geometry, functional inequalities imply their counterparts
for convex bodies. However, these standard arguments are insufficient
in order to derive Theorem \ref{thm:main-santalo} from Theorem \ref{thm:func-lc}:
The natural choices of $f$ and $g$ are $f(x)=\exp\left(-\frac{1}{2}\nn x_{K}^{2}\right)$
and $g(x)=\exp\left(-\frac{1}{2}\nn x_{K^{\circ}}^{2}\right)$, where
\[
\nn x_{K}=\inf\left\{ \lambda>0:\ \frac{x}{\lambda}\in K\right\} 
\]
 is the Minkowski functional associated to $K$. These functions satisfy
assumption (\ref{eq:lc-cond}), but there is no simple relation between
$\int f\dd\mu$ and $\mu(K)$. 

We will derive Theorem \ref{thm:main-santalo} from an entire family
of inequalities, interpolating between Theorem \ref{thm:main-santalo}
and Theorem \ref{thm:func-lc}. 
\begin{thm}
\label{thm:main-func}Fix $p>0$. Let $f,g:\RR^{n}\to[0,\infty)$
be even measurable functions, and assume that for all $x,y\in\RR^{n}$
we have 
\begin{equation}
f(x)g(y)\le\left(1-\left\langle x,y\right\rangle \right)_{+}^{p}.\label{eq:main-cond}
\end{equation}
 Let $\mu$ be an even log-concave measure on $\RR^{n}$. Then 
\begin{equation}
\int f\dd\mu\cdot\int g\dd\mu\le\left(\int\left(1-\left|x\right|^{2}\right)_{+}^{p/2}\dd\mu\right)^{2}.\label{eq:main-conclusion}
\end{equation}
\end{thm}

Here and below we use the notation $a_{+}=\max\left\{ a,0\right\} $.
If Theorem \ref{thm:func-lc} can be thought of as a weighted functional
Santaló inequality for log-concave functions, Theorem \ref{thm:main-func}
is naturally a weighted functional Santaló inequality for $\alpha$-concave
functions in the sense of Borell (\cite{BorellConvex1975}). In the
unweighted case where $\mu$ is the Lebesgue measure, and when $p$
is an integer, essentially the same inequality appeared already in
\cite{Artstein-AvidanEtAlSantalo2004}. There it was used in order
to derive the (unweighted) functional Santaló inequality for log-concave
functions. The formulation in \cite{Artstein-AvidanEtAlSantalo2004}
is a bit different, both because the functions $f$ and $g$ are assumed
to be $\frac{1}{p}$-concave, and because the right hand side of (\ref{eq:main-cond})
appears as $\left(1-\frac{\left\langle x,y\right\rangle }{p}\right)_{+}^{p}$.
However, one can easily check that the two formulations are equivalent,
and for us it will be more convenient to prove Theorem \ref{thm:main-func}
as stated. For a general $p>0$, but again in the unweighted case
when $\mu$ is the Lebesgue measure, Theorem \ref{thm:main-func}
is a special case of \cite[Proposition 3]{FradeliziMeyerFunctional2007}.
When the measure $\mu$ is unconditional, Theorem \ref{thm:main-func}
follows from the recent \cite[Corollary 4.2]{LangharstetalCostinduced2026}.
In fact, using our Theorem \ref{thm:main-santalo} one can immediately
generalize Corollary 4.2 of \cite{LangharstetalCostinduced2026} to
general even log-concave measures. 

After an appropriate rescaling, Theorem \ref{thm:main-func} implies
Theorem \ref{thm:func-lc} in the limit $p\to\infty$. It will also
easily imply Theorem \ref{thm:main-santalo} by taking the limit $p\to0^{+}$. 

There is a natural connection between weighted Santaló type results
and contraction theorems. To explain the connection, let us give a
short proof of Klartag's Theorem \ref{thm:func-lc}. This is really
nothing more than Klartag's original proof, presented in a way that
will be convenient for us. 

Given $f$, $g$ and $\mu$ as in Theorem \ref{thm:func-lc}, we define
$w(x)=e^{-\frac{\left|x\right|^{2}}{2}}$ and let $\gamma$ be the
standard Gaussian measure on $\RR^{n}$, i.e. $\frac{\dd\gamma}{\dd x}=\frac{1}{(2\pi)^{n/2}}w(x)$.
We now perform the change of functions 
\[
\widetilde{f}(x)=\frac{f(x)}{w(x)}\quad\text{and}\quad\widetilde{g}(x)=\frac{g(x)}{w(x)}.
\]
 Also, if $\frac{\dd\mu}{\dd x}=e^{-V}$ consider the \emph{probability}
measure $\nu$ on $\RR^{n}$ with essentially the same density $\frac{\dd\nu}{\dd\gamma}=\frac{1}{Z}e^{-V}$
but with respect to the standard Gaussian measure $\gamma$. Here
and below, $Z=\int e^{-V}\dd\gamma$ is the normalization constant.
Writing down the condition (\ref{eq:lc-cond}) and the conclusion
(\ref{eq:lc-conclusion}) in terms of the new functions and measure,
we see that Theorem \ref{thm:func-lc} is completely equivalent to
the following theorem. 
\begin{thm}[Klartag \cite{KlartagMarginals2007}, restated]
 \label{thm:lc-restated}Let $\widetilde{f},\widetilde{g}:\RR^{n}\to[0,\infty)$
be even measurable functions, and assume that for all $x,y\in\RR^{n}$
we have 
\[
\widetilde{f}(x)\widetilde{g}(y)\le e^{\frac{1}{2}\left|x-y\right|^{2}}.
\]
 Let $\nu$ be an even probability measure on $\RR^{n}$ which is
more log-concave than $\gamma$, i.e. $\frac{\dd\nu}{\dd\gamma}=e^{-V}$
for a convex function $V:\RR^{n}\to(-\infty,\infty]$. Then 
\[
\int\widetilde{f}\dd\nu\cdot\int\widetilde{g}\dd\nu\le1.
\]
\end{thm}

Note that the case $\nu=\gamma$ is equivalent to the case that $\mu$
is the Lebesgue measure in Theorem \ref{thm:func-lc}, i.e. to the
well-known functional Santaló inequality. To prove Theorem \ref{thm:lc-restated},
and therefore Theorem \ref{thm:func-lc}, we use the celebrated Caffarelli
contraction theorem.
\begin{thm}[Caffarelli \cite{CaffarelliMonotonicity2000}]
\label{thm:caffarelli} Let $\nu$ be a probability measure on $\RR^{n}$
which is more log-concave than $\gamma$. Then there exists a map
$T:\RR^{n}\to\RR^{n}$ such that: 
\begin{enumerate}
\item $T$ pushes forward the measure $\gamma$ to $\nu$: for all test
functions $\phi:\RR^{n}\to\RR$ we have 
\[
\int\left(\phi\circ T\right)\dd\gamma=\int\phi\dd\nu.
\]
 
\item $T$ contracts the Euclidean distance: for all $x,y\in\RR^{n}$ we
have $\left|Tx-Ty\right|\le\left|x-y\right|$. 
\end{enumerate}
Moreover, if $\nu$ is even then $T$ satisfies $T(-x)=-Tx$. 
\end{thm}

In Caffarelli’s proof of the theorem, $T$ is the optimal transport
map from $\gamma$ to $\nu$ for the quadratic cost. We refer to Kolesnikov
(\cite{KolesnikovMass2010}) for an exposition of the proof. For our
purposes it suffices to construct any contraction pushing $\gamma$
to $\nu$. Kim and Milman (\cite{KimMilmanGeneralization2012}) construct
such a map by evolving $\frac{\dd\nu}{\dd\gamma}$ under the Ornstein--Uhlenbeck
semigroup and taking a limit of the inverse flow maps. It is this
construction that we adapt in this paper. 

To see that Theorem \ref{thm:caffarelli} immediately implies Theorem
\ref{thm:lc-restated}, let $\widetilde{f}$ and $\widetilde{g}$
be as in the theorem. Then $\widetilde{f}\circ T$ and $\widetilde{g}\circ T$
are even, and also satisfy 
\[
\widetilde{f}(Tx)\widetilde{g}(Ty)\le e^{\frac{1}{2}\left|Tx-Ty\right|^{2}}\le e^{\frac{1}{2}\left|x-y\right|^{2}}.
\]
 Therefore using the known inequality for $\nu=\gamma$ we obtain
\[
\int\widetilde{f}\dd\nu\cdot\int\widetilde{g}\dd\nu=\int\left(\widetilde{f}\circ T\right)\dd\gamma\cdot\int\left(\widetilde{g}\circ T\right)\dd\gamma\le1,
\]
which completes the proof. 

In the same way that Klartag's result is related to Caffarelli's contraction
theorem, our main Theorem \ref{thm:main-func} is related to a new
contraction theorem on the hyperbolic space. To state this new theorem,
let $B$ denote the open unit ball in $\RR^{n}$. In the Klein model
of the hyperbolic space, $B$ is equipped with the metric 
\begin{equation}
g_{x}(u,v)=\frac{\left\langle u,v\right\rangle }{1-\left|x\right|^{2}}+\frac{\left\langle x,u\right\rangle \left\langle x,v\right\rangle }{\left(1-\left|x\right|^{2}\right)^{2}}.\label{eq:klein-metric}
\end{equation}
 The induced hyperbolic distance between $x,y\in B$ is then 
\[
\dh(x,y)=\arcosh\left(\frac{1-\left\langle x,y\right\rangle }{\sqrt{\left(1-\left|x\right|^{2}\right)\left(1-\left|y\right|^{2}\right)}}\right).
\]
 Finally, for $\beta>0$ we let $\gamma_{\beta}$ be the probability
measure on $B$ with density $\frac{\dd\gamma_{\beta}}{\dd x}=\frac{1}{Z}\left(1-\left|x\right|^{2}\right)^{\beta}$
with respect to the Lebesgue measure on $B$. This is the same as
having density $\frac{1}{Z}\left(1-\left|x\right|^{2}\right)^{\beta+\frac{n+1}{2}}$
with respect to the Riemannian volume, but we will not require this
fact. Our next main theorem then reads as follows.
\begin{thm}
\label{thm:main-contraction}Fix $\beta>0$, and let $\nu$ be a probability
measure on $B$ which is more log-concave than $\gamma_{\beta}$,
meaning that $\frac{\dd\nu}{\dd\gamma_{\beta}}=e^{-V}$ for $V:B\to(-\infty,\infty]$
which is convex in the usual Euclidean sense. Then there exists a
map $T:B\to B$ such that: 
\begin{enumerate}
\item $T$ pushes forward the measure $\gamma_{\beta}$ to $\nu$. 
\item $T$ contracts the hyperbolic distance: $\dh(Tx,Ty)\le\dh(x,y)$ for
all $x,y\in B$. 
\end{enumerate}
Moreover, if $\nu$ is even then $T$ satisfies $T(-x)=-Tx$.
\end{thm}

Unfortunately, deriving Theorem \ref{thm:main-func} from Theorem
\ref{thm:main-contraction} is not as clean as the proof we just saw.
To see the connection between the theorems, but also the thorny issue,
let us try and repeat the previous argument. Let $f$, $g$ and $\mu$
be as in Theorem \ref{thm:main-func}. Define $w_{p}:\RR^{n}\to\RR$
by $w_{p}(x)=\left(1-\left|x\right|^{2}\right)_{+}^{\frac{p}{2}}$,
and consider the functions $\widetilde{f},\widetilde{g}:B\to\RR$
defined by 
\[
\widetilde{f}(x)=\frac{f(x)}{w_{p}(x)}\quad\text{and }\widetilde{g}(x)=\frac{g\left(x\right)}{w_{p}(x)}.
\]
Using (\ref{eq:main-cond}) we see that for all $x,y\in B$ we have
\[
\widetilde{f}(x)\widetilde{g}(y)\le\frac{1}{w_{p}(x)w_{p}(y)}\left(1-\left\langle x,y\right\rangle \right)^{p}=\left(\cosh\dh(x,y)\right)^{p}.
\]
 This connection between functional inequalities of the form (\ref{eq:main-conclusion})
and the hyperbolic distance $\dh$ was also noticed by Fradelizi,
Gozlan, Sadovsky and Zugmeyer in \cite{FradelizietalTransportentropy2024}.
Their work uses this connection in order to derive from the unweighted
version of (\ref{eq:main-conclusion}) a transport-entropy inequality
for the cost $c(x,y)=p\cdot\log\cosh\dh\left(\frac{x}{\sqrt{p}},\frac{y}{\sqrt{p}}\right)$. 

Next, we know that $\frac{\dd\mu}{\dd x}=e^{-V}$ for an even convex
function $V:\RR^{n}\to(-\infty,\infty]$, and we let $\nu$ be the
probability measure on $B$ with $\frac{\dd\nu}{\dd\gamma_{p/2}}=\frac{1}{Z}e^{-V}$.
Using Theorem \ref{thm:main-contraction}, let $T:B\to B$ be the
odd hyperbolic contraction pushing $\gamma_{p/2}$ to $\nu$. The
functions $\widetilde{f}\circ T$ and $\widetilde{g}\circ T$ also
satisfy 
\begin{equation}
\widetilde{f}(Tx)\widetilde{g}(Ty)\le\left(\cosh\dh(Tx,Ty)\right)^{p}\le\left(\cosh\dh(x,y)\right)^{p}.\label{eq:contractions-cosh}
\end{equation}

We now undo our change of functions and define $F,G:B\to\RR$ by 
\begin{align*}
F(x) & =\left(\widetilde{f}\circ T\right)\left(x\right)w_{p}\left(x\right)\\
G(x) & =\left(\widetilde{g}\circ T\right)\left(x\right)w_{p}\left(x\right),
\end{align*}
and extend these functions to be $0$ outside of $B$. Then $F,G$
are even, and (\ref{eq:contractions-cosh}) implies that $F(x)G(y)\le\left(1-\left\langle x,y\right\rangle \right)_{+}^{p}$
for all $x,y\in\RR^{n}$. Using Theorem \ref{thm:main-func} in the
known case of the Lebesgue measure we deduce that 
\[
\int F\dd x\cdot\int G\dd x\le\left(\int\left(1-\left|x\right|^{2}\right)_{+}^{p/2}\dd x\right)^{2},
\]
and unraveling the notation and our normalization this is easily seen
to be equivalent to 
\begin{equation}
\int_{B}f\dd\mu\cdot\int_{B}g\dd\mu\le\left(\int\left(1-\left|x\right|^{2}\right)_{+}^{p/2}\dd\mu\right)^{2}.\label{eq:weak-concl}
\end{equation}
 This inequality is very similar to the result we wanted, but unfortunately
(\ref{eq:weak-concl}) is weaker than (\ref{eq:main-conclusion}),
since we are only integrating the left hand side on $B$ and not on
all of $\RR^{n}$. This seems like an inherent problem in our method:
unlike the function $w(x)=e^{-\frac{\left|x\right|^{2}}{2}}$, the
weight functions $w_{p}$ vanish outside of $B$, even though the
functions $f$ and $g$ may be positive there. Therefore one cannot
perform the procedure above on all of $\RR^{n}$ as was done for Theorem
\ref{thm:func-lc}.

In order to fix this issue and prove Theorem \ref{thm:main-func},
it will not suffice to consider Theorem \ref{thm:main-contraction}
as a black box. By inspecting its proof we will see how one can modify
the argument above and obtain an inequality on all of $\RR^{n}$.
In the next section we give an outline of the proof of Theorem \ref{thm:main-contraction},
and then explain how we extend the argument in order to derive Theorem
\ref{thm:main-func}. We will also discuss the structure of the paper,
and the (crucial!) role of AI in this work.

\section{Contractions and heat flows }\label{sec:proof-sketch}

We now give an overview of our proofs. Naturally we are not being
entirely precise, as we gloss over some technical details that will
be explained in future sections. 

\subsection{Proof overview for Theorem \ref{thm:main-contraction}}\label{subsec:contraction-sketch}

Our proof of the hyperbolic contraction theorem, Theorem \ref{thm:main-contraction},
is morally similar to the Kim--Milman proof of Theorem \ref{thm:caffarelli}.
Start with a probability measure $\nu$ on $B$ which is more log-concave
than $\gamma_{\beta}$, and write $\frac{\dd\nu}{\dd\gamma_{\beta}}=h_{0}=e^{-V}$.
For a smooth function $f:B\to\RR$ we consider 
\[
Lf=\div\left(A\cdot\nabla f\right)-2\beta\left\langle \nabla f,x\right\rangle ,
\]
 where $A(x)=I-x\otimes x$. As we will see, the operator $L$ is
precisely the Laplacian on the metric-measure space $\left(B,A^{-1},\gamma_{\beta}\right)$,
in the sense that we have the integration by parts formula 
\[
\int_{B}f\cdot Lg\dd\gamma_{\beta}=-\int_{B}\left\langle A\nabla f,\nabla g\right\rangle \dd\gamma_{\beta}
\]
 for all (say) smooth compactly supported functions $f,g:B\to\RR$.
A curious fact here is that the metric $A^{-1}$ is not the same as
the Klein Riemannian metric (\ref{eq:klein-metric}), but differs
from it by a conformal factor $1-\left|x\right|^{2}$. Still, this
operator $L$ was studied in the past by Kerkyacharian, Petrushev
and Xu (\cite{KerkyacharianEtAlGaussian2020}) and by Kyriazis, Petrushev
and Xu (\cite{KyriazisEtAlDecomposition2008}), under the name ``Jacobi
operator on the ball''. 

We now evolve $h_{0}$ according to the diffusion 
\[
\partial_{t}h_{t}=Lh_{t}.
\]

Using the results of \cite{KerkyacharianEtAlGaussian2020} and \cite{KyriazisEtAlDecomposition2008},
we show existence and regularity of the solution, as well as the fact
that $h_{t}\to\int h_{0}\dd\gamma_{\beta}=1$ as expected. Much more
surprisingly, we prove that the operator $L$ preserves log-concavity,
so $h_{t}=e^{-V_{t}}$ is log-concave on $B$ for all $t\ge0$. Here
it is very important that we are only studying functions defined on
$B$: A result of Kolesnikov (\cite{KolesnikovDiffusion2001}) shows
that under some mild regularity assumptions, if a diffusion semigroup
on all of $\RR^{n}$ preserves log-concavity, then its diffusion matrix
is constant and its drift is affine. In our case the diffusion matrix
$\ensuremath{A(x)=I-x\otimes x}$ is clearly non-constant. 

Next, let $\left\{ \nu_{t}\right\} $ be the measures with densities
$\frac{\dd\nu_{t}}{\dd\gamma_{\beta}}=h_{t}=e^{-V_{t}}$, and consider
the flow $\left\{ S_{t}\right\} _{t\ge0}$ with velocity vectors $A\nabla V_{t}$.
This means that $S_{t}x$ is the unique solution to 
\[
\partial_{t}\left(S_{t}x\right)=A(S_{t}x)\cdot\nabla V_{t}(S_{t}x),\quad S_{0}x=x.
\]
 It is standard to check that $S_{t}$ pushes forward $\nu$ to $\nu_{t}$.
Moreover, a direct differentiation will show that for all $x,y\in B$
\[
\partial_{t}\left(\dh(S_{t}x,S_{t}y)\right)\ge0,
\]
 so every $S_{t}$ is an expanding map, and the inverse $S_{t}^{-1}$is
a contraction pushing forward $\nu_{t}$ to $\nu$. Since $h_{t}\to1$
we have that $\nu_{t}\to\gamma_{\beta}$ in an appropriate sense.
We therefore carefully take the limit $t\to\infty$ and construct
the map $S_{\infty}^{-1}$, which is our required contraction. 

\subsection{Contractions beyond the unit ball}

As we already saw, Theorem \ref{thm:main-contraction} with $\beta=\frac{p}{2}$
is directly related to Theorem \ref{thm:main-func}, but cannot be
used as a black box to prove the general statement. It is also not
clear how to extend the flow $\partial_{t}h_{t}=Lh_{t}$ beyond $B$,
as our operator $L$ is no longer elliptic outside of $B$. As is
evident from Kolesnikov's theorem (\cite{KolesnikovDiffusion2001}),
no extension of our diffusion will preserve log-concavity on all of
$\RR^{n}$. 

We therefore argue differently: Let $\mu$ be the measure from Theorem
\ref{thm:main-func}, with density $\frac{\dd\mu}{\dd x}=h_{0}=e^{-V_{0}}$
on all of $\RR^{n}$. We evolve $h_{0}$ only on $B$ by setting $\partial_{t}h_{t}=Lh_{t}$
as before. This preserves log-concavity. We now extend every $V_{t}=-\log h_{t}$
from $B$ to all of $\RR^{n}$, by taking the minimal convex extension
\[
\overline{V}_{t}(x)=\max_{y\in\overline{B}}\left\{ V_{t}(y)+\left\langle \nabla V_{t}(y),x-y\right\rangle \right\} .
\]
Note that $\overline{V}_{0}$ need not equal our original potential
$V_{0}$ outside of $B$. However, $\overline{V}_{0}\le V_{0}$ everywhere
and $\overline{V}_{0}=V_{0}$ on $B$, so replacing $V_{0}$ by $\ensuremath{\overline{V}_{0}}$
can only increase the left-hand side of (\ref{eq:main-conclusion}),
while its right-hand side stays unchanged. The extended functions
$\overline{h}_{t}=e^{-\overline{V}_{t}}$ are no longer a solution
of the evolution $\partial_{t}\overline{h}_{t}=L\overline{h}_{t}$
on all of $\RR^{n}$, but as we will see they do satisfy $\partial_{t}\overline{h}_{t}\ge L\overline{h}_{t}$
in the distributional sense -- note that the extended $\overline{h}_{t}$
need not be smooth. 

We now argue as before, by letting $\left\{ S_{t}\right\} $ be the
flow that solves 
\begin{equation}
\partial_{t}\left(S_{t}x\right)=A(S_{t}x)\cdot\nabla\overline{V}_{t}(S_{t}x),\quad S_{0}x=x\label{eq:ext-flow}
\end{equation}
 and letting $\mu_{t}$ be the measure on $\RR^{n}$ with density
$\frac{\dd\mu_{t}}{\dd x}=\overline{h}_{t}$ . We will need to explain
exactly what we mean by the flow (\ref{eq:ext-flow}) since $\overline{V}_{t}$
is not smooth outside of $B$, but there is known machinery to construct
such flows. Alternatively one could work with smooth approximations
$\overline{V}_{t}^{\epsilon}$ to $\overline{V}_{t}$, which would
have been more elementary, but working directly with the non-smooth
flow makes the proof more transparent. 

Write $\omega(x)=\sqrt{\big|1-|x|^{2}\big|}$, which makes sense for
all $x\in\RR^{n}$ with $\left|x\right|\ne1$, and consider the \emph{signed}
expression
\[
K(x,y)=\frac{1-\left\langle x,y\right\rangle }{\omega(x)\omega(y)}.
\]
 We will see that if $\left|x\right|\ne1$ then $\left|S_{t}x\right|\ne1$
for all $t>0$, and therefore the expression $K(S_{t}x,S_{t}y)$ makes
sense for all $x$ and $y$ not on the unit sphere. Like in the proof
of Theorem \ref{thm:main-contraction}, direct differentiation will
show that 
\[
\partial_{t}\left(K(S_{t}x,S_{t}y)\right)=\frac{\left\langle S_{t}x-S_{t}y,\nabla\overline{V}_{t}(S_{t}x)-\nabla\overline{V}_{t}(S_{t}y)\right\rangle }{\omega(S_{t}x)\omega(S_{t}y)}\ge0.
\]
 From here we easily conclude that given functions $f,g:\RR^{n}\to[0,\infty)$
as in Theorem \ref{thm:main-func}, the functions $F_{t}$ and $G_{t}$
defined by 
\[
\frac{F_{t}}{\omega^{p}}=\frac{f}{\omega^{p}}\circ S_{t}^{-1},\qquad\frac{G_{t}}{\omega^{p}}=\frac{g}{\omega^{p}}\circ S_{t}^{-1},
\]
 also satisfy $F_{t}(x)G_{t}(y)\le\left(1-\left\langle x,y\right\rangle \right)_{+}^{p}$
for all $x,y\in\RR^{n}$. Moreover, from the fact that $\partial_{t}\overline{h}_{t}\ge L\overline{h}_{t}$
we will show that
\[
\left(S_{t}\right)_{\sharp}\left(\omega^{p}\overline{h}_{0}\dd x\right)\le\omega^{p}\overline{h}_{t}\dd x.
\]
This easily implies that $\int f\dd\mu\le\int F_{t}\overline{h}_{t}\dd x$.
Letting $t\to\infty$ we conclude, at least formally, that 
\begin{align*}
\int f\dd\mu\cdot\int g\dd\mu & \le\int F_{\infty}\overline{h}_{\infty}\dd x\cdot\int G_{\infty}\overline{h}_{\infty}\dd x=\left(\overline{h}_{\infty}\right)^{2}\int F_{\infty}\dd x\cdot\int G_{\infty}\dd x\\
 & \le\left(\frac{\int w_{p}\dd\mu}{\int w_{p}\dd x}\right)^{2}\left(\int w_{p}\dd x\right)^{2}=\left(\int w_{p}\dd\mu\right)^{2},
\end{align*}
 where in the main inequality we used the fact that Theorem \ref{thm:main-func}
is known for the Lebesgue measure. To make this argument rigorous
it is easier to just use the fact that $\overline{h}_{t}(x)\le\overline{h}_{t}(0)$
for all $x\in\RR^{n}$, and apply the Lebesgue case of Theorem \ref{thm:main-func}
to $F_{t}$ and $G_{t}$ instead of directly to $F_{\infty}$ and
$G_{\infty}$. In any case, this completes the proof of the theorem. 

\subsection{Structure of this paper}

The rest of this paper is organized as follows: In Section \ref{sec:contraction}
we carry out the proof of Theorem \ref{thm:main-contraction}, as
explained in Section \ref{subsec:contraction-sketch}. In Section
\ref{sec:extension} we prove the crucial estimate $\partial_{t}\overline{h}_{t}\ge L\overline{h}_{t}$
for the extended functions. Then in Section \ref{sec:main-ineq} we
prove Theorem \ref{thm:main-func} and derive Theorem \ref{thm:main-santalo}
from it.

\subsection{Statement of AI use}

This result was derived ``in collaboration'' with ChatGPT-6.2 Astra.
The author suggested the general strategy of proving Theorem \ref{thm:main-func}
by generalizing Caffarelli's contraction theorem. In the author's
opinion, ChatGPT's most important contributions were:
\begin{itemize}
\item The precise choice of the operator $L$ which preserves log-concavity,
including the non-obvious metric $A^{-1}$. 
\item The idea of first working on $B$ and then taking the minimal convex
extension $\VV_{t}$, instead of searching directly for a suitable
flow on all of $\RR^{n}$. 
\end{itemize}
ChatGPT's original proof was much more complicated and less transparent
than the current version, which the author obtained after long discussions
with ChatGPT. The author wrote the current version of the paper himself,
including the details of the proofs, and fully stands behind it. The
one exception to this is the proof of Lemma \ref{lem:weighted-transport},
which is technical and is needed to handle the non-smoothness of the
functions $\VV_{t}$ -- some details of this proof were written by
ChatGPT. ChatGPT was also used for proofreading the text and minor
corrections. 

\subsection{Acknowledgements}

The author is supported by Israel Science Foundation grant no. 2574/24,
and by NSF-BSF grant no. 2022707. 

\section{The hyperbolic contraction theorem}\label{sec:contraction}

In this section we prove Theorem \ref{thm:main-contraction}. Recall
from Section \ref{sec:proof-sketch} that we are interested in the
diffusion operator 
\[
Lf=\div\left(A\cdot\nabla f\right)-2\beta\left\langle \nabla f,x\right\rangle ,
\]
 defined for smooth functions $f:B\to\RR$, where $A(x)=I-x\otimes x$. 

Recall that $\frac{\dd\gamma_{\beta}}{\dd x}=\rho_{\beta}$, where
$\rho_{\beta}(x)=\frac{1}{Z}\left(1-\left|x\right|^{2}\right)^{\beta}$.
Note that $Ax=\left(1-\left|x\right|^{2}\right)x$, and therefore
\[
A\cdot\nabla\log\rho_{\beta}=A\cdot\frac{\beta}{1-\left|x\right|^{2}}\cdot\left(-2x\right)=-\frac{2\beta}{1-\left|x\right|^{2}}Ax=-2\beta x.
\]
 This means that 
\begin{equation}
\frac{1}{\rho_{\beta}}\div\left(\rho_{\beta}\cdot A\nabla f\right)=\div\left(A\nabla f\right)+\left\langle \frac{\nabla\rho_{\beta}}{\rho_{\beta}},A\nabla f\right\rangle =\div\left(A\nabla f\right)+\left\langle A\nabla\log\rho_{\beta},\nabla f\right\rangle =Lf,\label{eq:L-in-div}
\end{equation}
 so $L$ is precisely the Laplacian on the metric measure space $(B,A^{-1},\gamma_{\beta})$.
Slightly more generally, we have the following integration by parts
lemma:
\begin{lem}
For $f,g\in C^{\infty}\left(\overline{B}\right)$ we have 
\begin{equation}
\int_{B}fLg\dd\gamma_{\beta}=-\int_{B}\left\langle A\nabla f,\nabla g\right\rangle \dd\gamma_{\beta}.\label{eq:L-by-parts}
\end{equation}
\end{lem}

\begin{proof}
Let $B_{r}$ be the ball of radius $r<1$. Then 
\begin{align*}
\int_{B_{r}}fLg\dd\gamma_{\beta} & =\int_{B_{r}}f\div\left(\rho_{\beta}A\nabla g\right)=-\int_{B_{r}}\left\langle \nabla f,\rho_{\beta}A\nabla g\right\rangle +\int_{\partial B_{r}}\left\langle \rho_{\beta}f\cdot A\nabla g,n_{\partial B_{r}}\right\rangle \\
 & =-\int_{B_{r}}\left\langle A\nabla f,\nabla g\right\rangle \dd\gamma_{\beta}+\frac{1}{Z}\left(1-r^{2}\right)^{\beta}\int_{\partial B_{r}}\left\langle f\nabla g,A\left(\frac{x}{r}\right)\right\rangle \\
 & =-\int_{B_{r}}\left\langle A\nabla f,\nabla g\right\rangle \dd\gamma_{\beta}+\frac{1}{Z}\left(1-r^{2}\right)^{\beta+1}\int_{\partial B_{r}}\left\langle f\nabla g,\frac{x}{r}\right\rangle .
\end{align*}
 Since $\left\langle f\nabla g,\frac{x}{\left|x\right|}\right\rangle $
is bounded on $B$ we may let $r\to1^{-}$ and obtain (\ref{eq:L-by-parts}).
\end{proof}
Next, we need the following basic results about the equation $\partial_{t}h_{t}=Lh_{t}$: 
\begin{lem}
\label{lem:jacobi-linear}For every $h_{0}\in C^{\infty}(\overline{B})$
the equation $\partial_{t}h_{t}=Lh_{t}$ has a unique solution smooth
on $[0,\infty)\times\overline{B}$, with initial value $h_{0}$. Moreover:
\begin{enumerate}
\item If $h_{0}$ is even so is $h_{t}$ for all $t$. 
\item $\int h_{t}\dd\gamma_{\beta}$ does not depend on $t$. 
\item $\min_{\overline{B}}h_{0}\le h_{t}\le\max_{\overline{B}}h_{0}$ for
all $t$.
\item $h_{t}\to\int_{B}h_{0}\dd\gamma_{\beta}$ as $t\to\infty$, uniformly
on $\overline{B}$. 
\end{enumerate}
\end{lem}

The reason Lemma \ref{lem:jacobi-linear} is not entirely standard
and does not follow from standard regularity results is that the operator
$L$ is not uniformly elliptic on $B$, and in fact degenerates on
$\partial B$. The least trivial issue here is the regularity of $h_{t}$
up to the boundary of $B$. The following proof is therefore the only
part of Section \ref{sec:contraction} which is not entirely self-contained:
\begin{proof}
The spectral decomposition of $L$ in $L^{2}\left(\gamma_{\beta}\right)$
is straightforward: Let $V_{k}$ be the space of polynomials of degree
$\le k$ which are orthogonal in $L^{2}\left(\gamma_{\beta}\right)$
to all polynomials of degree $\le k-1$. Then 
\[
Lq=-\lambda_{k}q\text{ for all }q\in V_{k},
\]
 where $\lambda_{k}=k(k+n+2\beta)$. This is \cite[equation (1.6)]{KerkyacharianEtAlGaussian2020}. 

Let $P_{k}$ be the orthogonal projection to $V_{k}$. For $u\in C^{\infty}\left(\overline{B}\right)$
and $m\ge0$ we define 
\[
N_{m}(u)=\sup_{k\ge0}\left(1+k\right)^{m}\nn{P_{k}u}_{L^{2}(\gamma_{\beta})}.
\]
Kyriazis--Petrushev--Xu prove in \cite[Lemma 2.6]{KyriazisEtAlDecomposition2008}
that $N_{m}(u)<\infty$, and this collection of norms generates the
usual topology on $C^{\infty}\left(\overline{B}\right)$. In particular,
for every $r\ge0$ there exist $C_{r},M_{r}>0$ such that $\nn u_{C^{r}\left(\overline{B}\right)}\le C_{r}\cdot N_{M_{r}}(u).$
Applying this to $u=P_{k}h_{0}$, we have for all $m\ge0$
\begin{equation}
\nn{P_{k}h_{0}}_{C^{r}\left(\overline{B}\right)}\le C_{r}\cdot(1+k)^{M_{r}}\nn{P_{k}h_{0}}_{L^{2}\left(\gamma_{\beta}\right)}\le C_{r}\cdot(1+k)^{M_{r}-m}N_{m}(h_{0}).\label{eq:KPX-bound}
\end{equation}
 We can now define, for every $N\ge0$, 
\[
H_{N}(t,x)=\sum_{k=0}^{N}e^{-\lambda_{k}t}\left(P_{k}h_{0}\right)(x).
\]
Because $\lambda_{k}$ grows polynomially in $k$, the bound (\ref{eq:KPX-bound})
with large enough $m$ shows that the sequence $H_{N}$ converges
in $C^{r}\left([0,T]\times\overline{B}\right)$ for all $T>0$ and
all $r>0$. This means $h_{t}(x)=\lim_{N\to\infty}H_{N}(t,x)$ defines
a smooth function on $[0,\infty)\times\overline{B}$. Moreover since
$\partial_{t}H_{N}=LH_{N}$, the same holds for $h_{t}$. At time
$t=0$ we clearly have 
\[
H_{N}(0,\cdot)=\sum_{k=0}^{N}P_{k}h_{0}\xrightarrow{N\to\infty}h_{0}.
\]
 Therefore $h_{t}$ is the required solution. To show uniqueness,
if $\widetilde{h}_{t}$ is another solution then for $f_{t}=h_{t}-\widetilde{h}_{t}$
we have 
\[
\partial_{t}\left(\int_{B}f_{t}^{2}\dd\gamma_{\beta}\right)=2\int_{B}f_{t}\cdot\partial_{t}f_{t}\dd\gamma_{\beta}=2\int_{B}f_{t}\cdot Lf_{t}\dd\gamma_{\beta}=-2\int_{B}\left\langle A\nabla f_{t},\nabla f_{t}\right\rangle \dd\gamma_{\beta}\le0.
\]
Since $f_{0}=0$, it follows that $f_{t}=0$ for all $t$. Evenness
follows from uniqueness, since when $h_{0}$ is even $h_{t}(x)$ and
$h_{t}(-x)$ solve the same initial-value problem.

Since $\partial_{t}\left(\int h_{t}\dd\gamma_{\beta}\right)=\int1\cdot Lh_{t}\dd\gamma_{\beta}=0$,
the integral $\int h_{t}\dd\gamma_{\beta}$ does not depend on $t$.
By \cite[Theorem 1.1]{KerkyacharianEtAlGaussian2020}, $\ensuremath{e^{tL}}$
preserves positivity, and since it fixes constants, we have $\ensuremath{\min_{\bar{B}}h_{0}\le h_{t}\le\max_{\bar{B}}h_{0}}.$
Finally, using (\ref{eq:KPX-bound}) with $r=0$ and $m=M_{0}+2$
shows that $\sum_{k=1}^{\infty}\nn{P_{k}h_{0}}_{C\left(\overline{B}\right)}<\infty$,
and therefore 
\begin{align*}
\nn{h_{t}-\int_{B}h_{0}\dd\gamma_{\beta}}_{C\left(\overline{B}\right)} & =\nn{h_{t}-P_{0}h_{0}}_{C\left(\overline{B}\right)}=\nn{\sum_{k=1}^{\infty}e^{-\lambda_{k}t}P_{k}h_{0}}_{C\left(\overline{B}\right)}\\
 & \le e^{-\lambda_{1}t}\sum_{k=1}^{\infty}\nn{P_{k}h_{0}}_{C\left(\overline{B}\right)}\xrightarrow{t\to\infty}0.
\end{align*}
\end{proof}
Our next goal is the much more surprising fact that our flow preserves
log-concavity:
\begin{lem}
\label{lem:lc-preserve}Let $V_{0}\in C^{\infty}(\overline{B})$ be
convex, and let $h_{t}$ solve $\partial_{t}h_{t}=Lh_{t}$ with $h_{0}=e^{-V_{0}}$.
Then $V_{t}=-\log h_{t}$ is convex on $\overline{B}$ for every $t\ge0$.
\end{lem}

\begin{proof}
By Lemma \ref{lem:jacobi-linear}, $h_{t}\ge\min_{\overline{B}}h_{0}>0$,
so $V_{t}$ is smooth up to the boundary. For this proof we suppress
the time subscript, writing $h$ and $V$ instead of $h_{t}$ and
$V_{t}$. Also, for a fixed unit vector $e$, we write $V_{e}=\partial_{e}V$
and $V_{ee}=\partial_{ee}V$. Finally, we write $L_{\beta}$ for $L$
to make its dependence on $\beta$ explicit. 

Not surprisingly, the idea of the proof is to write a differential
equation satisfied by $V_{ee}$, and then use a suitable maximum principle.
It turns out that the computations are most compact if we define $\PP=\partial_{t}-L_{\beta+2}$.
Indeed, we will first show that we have the identity 
\begin{align}
\mathcal{P}(hV_{ee})+2(n+2\beta+2)hV_{ee} & =2h\left(V_{e}^{2}+2V_{e}\langle x,\nabla V_{e}\rangle-\langle A\nabla V_{e},\nabla V_{e}\rangle\right)\nonumber \\
 & =2h\left(\left(V_{e}+\langle x,\nabla V_{e}\rangle\right)^{2}-|\nabla V_{e}|^{2}\right).\label{eq:jac}
\end{align}
Toward this goal, first note that for every $f\in C^{\infty}\left(\overline{B}\right)$
we have 
\begin{align}
L_{\beta}f & =\div\left(A\nabla f\right)-2\beta\left\langle x,\nabla f\right\rangle =\div\left(\nabla f-\left\langle \nabla f,x\right\rangle x\right)-2\beta\left\langle x,\nabla f\right\rangle \nonumber \\
 & =\Delta f-\left\langle \nabla^{2}f\cdot x+\nabla f,x\right\rangle -\left\langle \nabla f,x\right\rangle \cdot\div\left(x\right)-2\beta\left\langle x,\nabla f\right\rangle \label{eq:L-as-div}\\
 & =\tr\left(A\cdot\nabla^{2}f\right)-(n+1+2\beta)\left\langle x,\nabla f\right\rangle .\nonumber 
\end{align}
 Write for simplicity $a=n+1+2\beta$. Differentiating in direction
$e$ gives $\partial_{e}A=-x\otimes e-e\otimes x$, so 
\begin{align}
\partial_{e}\left(L_{\beta}f\right) & =\tr\left(\partial_{e}A\cdot\nabla^{2}f\right)-af_{e}+L_{\beta}f_{e}=-2\left\langle \nabla^{2}f\cdot e,x\right\rangle -af_{e}+L_{\beta}f_{e}\label{eq:L-commute}\\
 & =L_{\beta}f_{e}-2\left\langle x,\nabla f_{e}\right\rangle -af_{e}=L_{\beta+1}f_{e}-af_{e}.\nonumber 
\end{align}
 Therefore we see that for our flow $\left\{ h_{t}\right\} $ we have
\begin{align*}
\PP h & =L_{\beta}h-L_{\beta+2}h=4\left\langle \nabla h,x\right\rangle \\
\PP h_{e} & =\partial_{e}\left(L_{\beta}h\right)-L_{\beta+2}h_{e}=L_{\beta+1}h_{e}-ah_{e}-L_{\beta+2}h_{e}=2\left\langle \nabla h_{e},x\right\rangle -ah_{e}\\
\PP h_{ee} & =\partial_{ee}\left(L_{\beta}h\right)-L_{\beta+2}h_{ee}=\partial_{e}\left(L_{\beta+1}h_{e}-ah_{e}\right)-L_{\beta+2}h_{ee}\\
 & =\left(L_{\beta+2}h_{ee}-(a+2)h_{ee}\right)-ah_{ee}-L_{\beta+2}h_{ee}=-2(a+1)h_{ee}.
\end{align*}
Using these relations, as well as the product rule
\begin{equation}
\PP\left(fg\right)=f\PP g+g\PP f-2\left\langle A\nabla f,\nabla g\right\rangle \label{eq:P-product}
\end{equation}
 and the identity $hV_{ee}=\frac{h_{e}^{2}}{h}-h_{ee}$, verifying
(\ref{eq:jac}) is tedious yet straightforward. 

Having (\ref{eq:jac}), we can prove the assertion. Fix $T>0$. By
smoothness and compactness, we may choose $C>0$ such that
\[
C+2(a+1)+2V_{ee}(t,x)>0\qquad\text{for all }(t,x,e)\in[0,T]\times\overline{B}\times\SS^{n-1}.
\]
 Suppose $e^{-Ct}hV_{ee}$ has a negative minimum $m$ on this set,
attained at $(t_{*},x_{*},e_{*})$. Convexity of $V_{0}$ gives $t_{*}>0$.
Minimization in $e$ shows that $e_{*}$ is an eigenvector of $\nabla^{2}V(t_{*},x_{*})$.
Therefore 
\[
\nabla V_{e_{\ast}}=D^{2}V\cdot e_{\ast}=\lambda e_{\ast},
\]
 and taking the inner product of both sides with $e_{\ast}$ we see
that $\lambda=V_{e_{\ast}e_{\ast}}$. Using the product rule (\ref{eq:P-product})
and (\ref{eq:jac}) gives, at the point $(t_{*},x_{*},e_{*})$, 
\begin{align*}
\mathcal{P}(e^{-Ct}hV_{ee}) & =e^{-Ct}\PP\left(hV_{ee}\right)-Ce^{-Ct}hV_{ee}\\
 & =e^{-Ct}\left(2h\left(\left(V_{e}+\langle x,\nabla V_{e}\rangle\right)^{2}-V_{ee}^{2}\right)-2(a+1)hV_{ee}-ChV_{ee}\right)\\
 & =e^{-Ct}\cdot2h\left(V_{e}+\langle x,\nabla V_{e}\rangle\right)^{2}-m\left(C+2(a+1)+2V_{ee}\right)>0
\end{align*}
 by the choice of $C$ and the fact that $m<0$.

On the other hand, since $e^{-Ct}hV_{ee}$ attains a minimum at $(t_{*},x_{*},e_{*})$,
we know that $\partial_{t}(e^{-Ct}hV_{ee})\le0$ -- the inequality
instead of an equality accounts for the fact that we may have $t^{\ast}=T$
so we must take the derivative from the left. We also claim that $L_{\beta+2}f(x_{*})\ge0$
whenever $f\in C^{\infty}\left(\overline{B}\right)$ has a minimum
at $x_{*}$ on $\overline{B}$. To see that this is true even if $x_{*}\in\partial B$,
note that by Lemma \ref{lem:jacobi-linear} we have 
\[
\big(e^{sL_{\beta+2}}f\big)(x_{*})\ge\min_{\overline{B}}f=f(x_{*})
\]
 for all $s\ge0$, with equality for $s=0$, so we may differentiate
at $s=0$ from the right. Applying these facts we see that $\mathcal{P}(e^{-Ct}hV_{ee})\le0$,
which is a contradiction. 

It follows that $e^{-Ct}hV_{ee}\ge0$ on $[0,T]\times\overline{B}\times\SS^{n-1}$.
Since $h_{t}>0$ for all $t$ and $T$ was arbitrary, $V_{t}$ is
convex for every $t\ge0$.
\end{proof}
Having all the prerequisites in place, we are ready to prove Theorem
\ref{thm:main-contraction}. 
\begin{proof}[Proof of Theorem \ref{thm:main-contraction}]
Assume first that $\frac{\dd\nu}{\dd\gamma_{\beta}}=h_{0}=e^{-V_{0}}$
is smooth on $\overline{B}$ and strictly positive. Since $\nu$ is
a probability measure we know that $\int h_{0}\dd\gamma_{\beta}=1$.
Let $S_{0}$ be the identity and solve
\[
\partial_{t}(S_{t}x)=A(S_{t}x)\nabla V_{t}(S_{t}x).
\]

To check that the solution exists for all $x\in B$ and all $t>0$,
note that while the solution exists we have 
\begin{equation}
\partial_{t}\left(1-\left|S_{t}x\right|^{2}\right)=-2\left\langle A(S_{t}x)\nabla V_{t}(S_{t}x),S_{t}x\right\rangle =-2\left(1-\left|S_{t}x\right|^{2}\right)\left\langle \nabla V_{t}(S_{t}x),S_{t}x\right\rangle ,\label{eq:diff-distance}
\end{equation}
 so 
\begin{equation}
1-\left|S_{t}x\right|^{2}=\left(1-\left|x\right|^{2}\right)\exp\left(-2\int_{0}^{t}\left\langle \nabla V_{s}(S_{s}x),S_{s}x\right\rangle \dd s\right).\label{eq:diff-dist-integrated}
\end{equation}
 In particular if we fix $T>0$ and define 
\[
M_{T}=\max\left\{ \left|\nabla V_{t}(y)\right|\ :\ y\in\overline{B},\ t\in[0,T]\right\} <\infty,
\]
 then up to time $T$ we have 
\[
1-\left|S_{t}x\right|^{2}\ge\left(1-\left|x\right|^{2}\right)e^{-2T\cdot M_{T}}.
\]
 Therefore the trajectory $\left\{ S_{t}x\right\} _{t\in[0,T]}$ remains
in a compact subset of $B$, so it can be extended beyond time $T$.
As $T>0$ was arbitrary, the solution is defined for all $t>0$. Solving
backward in time using the same argument shows that every $S_{t}$
is a diffeomorphism of $B$. 

Next, write $\rho_{\beta}=\frac{\dd\gamma_{\beta}}{\dd x}=\frac{1}{Z}\left(1-\left|x\right|^{2}\right)^{\beta}$
and let $\nu_{t}$ be the measure with $\frac{\dd\nu_{t}}{\dd\gamma_{\beta}}=h_{t}$.
By (\ref{eq:L-in-div}) we have 
\[
\partial_{t}(h_{t}\rho_{\beta})=Lh_{t}\cdot\rho_{\beta}=\div(\rho_{\beta}A\nabla h_{t})=-\div(h_{t}\rho_{\beta}A\nabla V_{t}).
\]
 This is the standard continuity equation, which shows that the flow
$S_{t}$ with velocity fields $A\nabla V_{t}$ pushes $\nu_{0}$ to
$\nu_{t}$ -- to check this one can just differentiate and verify
that $h_{t}(S_{t}x)\rho_{\beta}(S_{t}x)\det DS_{t}(x)$ is constant
in $t$. 

We now prove that $S_{t}$ expands the Klein distance $\dh$. Fix
$x,y\in B$, and write for brevity $x_{t}=S_{t}x$ and $y_{t}=S_{t}y$.
Writing $D_{t}=1-\left\langle x_{t},y_{t}\right\rangle $ we have
\begin{align*}
\dot{D}_{t} & =-\left\langle \dot{x}_{t},y_{t}\right\rangle -\left\langle x_{t},\dot{y}_{t}\right\rangle =-\left\langle A(x_{t})\nabla V_{t}(x_{t}),y_{t}\right\rangle -\left\langle x_{t},A(y_{t})\nabla V_{t}(y_{t})\right\rangle \\
 & =-\left\langle \nabla V_{t}(x_{t}),y_{t}\right\rangle +\left\langle \nabla V_{t}(x_{t}),x_{t}\right\rangle \left\langle x_{t},y_{t}\right\rangle -\left\langle x_{t},\nabla V_{t}(y_{t})\right\rangle +\left\langle \nabla V_{t}(y_{t}),y_{t}\right\rangle \left\langle x_{t},y_{t}\right\rangle .
\end{align*}
 Similarly, we already saw in (\ref{eq:diff-distance}) that 
\begin{align}
\partial_{t}\left(\log\left(1-\left|x_{t}\right|^{2}\right)\right) & =\frac{\partial_{t}\left(1-\left|x_{t}\right|^{2}\right)}{1-\left|x_{t}\right|^{2}}=-2\left\langle \nabla V_{t}\left(x_{t}\right),x_{t}\right\rangle .\label{eq:diff-log-dist}
\end{align}
 So for $E_{t}=\sqrt{\left(1-\left|S_{t}x\right|^{2}\right)\left(1-\left|S_{t}y\right|^{2}\right)}$
we have
\[
\partial_{t}\left(\log E_{t}\right)=-\left\langle \nabla V_{t}(x_{t}),x_{t}\right\rangle -\left\langle \nabla V_{t}(y_{t}),y_{t}\right\rangle .
\]
 It follows that 
\begin{align}
\partial_{t}\cosh\dh(x_{t},y_{t}) & =\partial_{t}\left(\frac{D_{t}}{E_{t}}\right)=\frac{1}{E_{t}}\left(\dot{D}_{t}-D_{t}\cdot\partial_{t}\left(\log E_{t}\right)\right)\label{eq:diff-hyp-dist}\\
 & =\frac{1}{E_{t}}\cdot\left\langle \nabla V_{t}(x_{t})-\nabla V_{t}(y_{t}),x_{t}-y_{t}\right\rangle \ge0,\nonumber 
\end{align}
 where we used the fact that $V_{t}$ is convex. Thus $T_{t}=S_{t}^{-1}$
is a contraction pushing $\nu_{t}$ to $\nu$.

All that remains is to carefully extract a converging subsequence
as $t\to\infty$. To do so, consider the hyperbolic ball 
\[
K_{R}=\left\{ x\in B:\ \dh(x,0)\le R\right\} ,
\]
 for large enough $R>0$ such that $\gamma_{\beta}(K_{R})>\frac{3}{4}$
and $\nu(K_{R})>\frac{3}{4}$. We therefore have $\nu_{t}\left(T_{t}^{-1}\left(K_{R}\right)\right)=\nu(K_{R})>\frac{3}{4}$
for all $t>0$. On the other hand, since $h_{t}\to1$ uniformly on
$\overline{B}$, it follows that 
\[
\nu_{t}(K_{R})\xrightarrow{t\to\infty}\gamma_{\beta}(K_{R})>\frac{3}{4}.
\]
 Therefore if $t$ is large enough, say $t>t_{0}$, then $\nu_{t}\left(K_{R}\right)>\frac{1}{2}$
which implies that $K_{R}\cap T_{t}^{-1}(K_{R})\ne\emptyset$. Picking
a point $p_{t}\in K_{R}\cap T_{t}^{-1}(K_{R})$, we have 
\[
\dh\left(0,T_{t}(0)\right)\le\dh(0,T_{t}(p_{t}))+\dh(T_{t}(p_{t}),T_{t}(0))\le\dh(0,T_{t}(p_{t}))+\dh(p_{t},0)\le2R.
\]

Now, for every large ball $K_{m}$ for $m\in\mathbb{N}$ and every
$x\in K_{m}$ we have 
\[
\dh\left(0,T_{t}x\right)\le\dh\left(0,T_{t}\left(0\right)\right)+\dh\left(T_{t}(0),T_{t}\left(x\right)\right)\le2R+\dh(0,x)\le2R+m,
\]
 so the family $\left\{ \left.T_{t}\right|_{K_{m}}\right\} _{t\ge t_{0}}$
is uniformly bounded. Since every $T_{t}$ is $1$-Lipschitz, this
family is also clearly equicontinuous. By Arzelà--Ascoli there is
a uniformly convergent subsequence. The standard diagonal argument
over $m$ shows that in fact we have a converging sequence $T_{t_{j}}\xrightarrow{j\to\infty}T$
on $B$, where the convergence is uniform on every $K_{m}$. Clearly
$T$ is a contraction. For every bounded continuous function $\phi:B\to\RR$
we have 
\[
\int_{B}\phi\dd\nu=\lim_{j\to\infty}\int\phi\left(T_{t_{j}}x\right)\dd\nu_{t_{j}}(x)=\lim_{j\to\infty}\int\phi\left(T_{t_{j}}x\right)h_{t_{j}}(x)\dd\gamma_{\beta}(x)=\int\left(\phi\circ T\right)\dd\gamma_{\beta},
\]
 say by the dominated convergence theorem. This shows that $T_{\sharp}\gamma_{\beta}=\nu$
as claimed. 

For general densities $h_{0}$ we use a standard approximation argument:
Set $h_{0}$ to be $0$ outside of $B$, and let $h_{0}^{(\delta)}$
be the convolution of $h_{0}$ with a centered Gaussian with covariance
$\delta I$, re-normalized such that $\int h_{0}^{(\delta)}\dd\gamma_{\beta}=1$.
Then every $h_{0}^{(\delta)}$ is smooth, log-concave, and $h_{0}^{(\delta)}\to h_{0}$
in $L^{1}(B,\dd x)$ as $\delta\to0$. Applying our construction for
every $h_{0}^{(\delta)}$ and repeating the same compactness argument,
we get the required contraction. By checking the proof one easily
verifies that $T$ is odd when $h_{0}$ is even. 
\end{proof}

\section{Extending the flow outside the ball}\label{sec:extension}

Let $h_{0}=e^{-V_{0}}$, where $V_{0}\in C^{\infty}(\overline{B})$
is convex, and let $h_{t}$ be the solution of $\partial_{t}h_{t}=Lh_{t}$
given by Lemma \ref{lem:jacobi-linear}. By Lemma \ref{lem:lc-preserve},
$V_{t}=-\log h_{t}$ is convex on $\overline{B}$ for every $t\ge0$.
We now extend $V_{t}$ to all of $\RR^{n}$ by defining 
\[
\VV_{t}(x)=\max_{z\in\overline{B}}\big\{ V_{t}(z)+\langle\nabla V_{t}(z),x-z\rangle\big\},\qquad\overline{h}_{t}(x)=e^{-\overline{V}_{t}(x)}.
\]
Recall from (\ref{eq:L-as-div}) that our operator $L$ may be written
as 
\[
Lf=\tr\big(A\nabla^{2}f\big)-a\langle x,\nabla f\rangle,
\]
 where $A(x)=I-x\otimes x$ and $a=n+1+2\beta$. We use the same formula
even outside of $B$, noticing that $L$ is no longer elliptic there. 
\begin{prop}
\label{prop:extension} $\overline{V}_{t}$ is the minimal convex
extension of $V_{t}$ to $\RR^{n}$. It is locally Lipschitz in $(t,x)$,
and is even if $V_{0}$ is even. Moreover,
\begin{equation}
\partial_{t}\overline{h}_{t}\ge L\overline{h}_{t}\label{eq:extended-supersolution}
\end{equation}
 in the sense of distributions on $(0,\infty)\times\RR^{n}$, with
equality on $(0,\infty)\times B$.
\end{prop}

\begin{proof}
Clearly $\VV_{t}$ is convex as the maximum of affine functions. Every
supporting plane 
\[
\ell_{t}^{(z)}(x)=V_{t}(z)+\langle\nabla V_{t}(z),x-z\rangle,\quad z\in\overline{B}
\]
 satisfies $\ell_{t}^{(z)}(x)\le V_{t}(x)$ with equality at $x=z$,
so $\VV_{t}=V_{t}$ on $\overline{B}$. If $\widetilde{V}_{t}$ is
any other convex extension then for the same reason we have $\ell_{t}^{(z)}\le\widetilde{V}_{t}$
for all $z\in B$, so $\VV_{t}\le\widetilde{V}_{t}$ and $\VV_{t}$
is the minimal convex extension. For every $T,R>0$ the functions
$\ell_{t}^{(z)}(x)$ are uniformly Lipschitz when $(t,x)\in[0,T]\times\left\{ \left|x\right|\le R\right\} $,
so their supremum $\VV_{t}$ is locally Lipschitz as well. 

On $\overline{B}$, writing $h_{t}=e^{-V_{t}}$ in $\partial_{t}h_{t}=Lh_{t}$
gives
\begin{equation}
\partial_{t}V_{t}=LV_{t}-\left\langle A\nabla V_{t},\nabla V_{t}\right\rangle .\label{eq:L-for-V}
\end{equation}
 We will prove that $\VV_{t}$ is a sub-solution to this equation,
i.e. that 
\begin{equation}
\partial_{t}\overline{V}_{t}\le L\overline{V}_{t}-\left\langle A\nabla\VV_{t},\nabla\VV_{t}\right\rangle \label{eq:VV-subsolution}
\end{equation}
in the sense of distributions on $(0,\infty)\times\RR^{n}$, with
equality on $\ensuremath{(0,\infty)\times B}$.

We first check the assertion at regular enough points $(t,x)$ for
$t>0$ and $x\notin\overline{B}$. Specifically, assume $(t,x)$ is
such that $\partial_{t}\overline{V}_{t}(x)$ exists and $\overline{V}_{t}$
has a second-order Taylor expansion at $x$. By Alexandrov's theorem
(\cite{AlexandrovAlmost1939}, see also e.g. \cite[Theorems 13.51 and 13.2(b)]{RockafellarWetsVariational1998})
and the local Lipschitz condition this holds at almost every point
$(t,x)$. 

By definition of $\VV_{t}$, there is a point $z\in\overline{B}$
such that $\VV_{t}(x)=\ell_{t}^{(z)}(x)$. Since we also have $\overline{V}_{t}(z)=V_{t}(z)=\ell_{t}^{(z)}(z)$,
it follows from the convexity of $\VV_{t}$ that $\VV_{t}=\ell_{t}^{(z)}$
on $[z,x]$. In particular, if $z\in B$ we may replace $z$ with
the unique point in $[z,x]\cap\partial B$ and assume $z\in\partial B$:
Indeed, write $[z,x]\cap\partial B=\left\{ y\right\} $. On $[z,x]$
the function $\VV_{t}-\ell_{t}^{(y)}=\ell_{t}^{(z)}-\ell_{t}^{(y)}$
is affine, non-negative, and vanishes at the interior point $y$.
It therefore vanishes on $[z,x]$, so in particular $\ell_{t}^{(y)}(x)=\VV_{t}(x)$. 

Since $\ell_{s}^{(z)}(y)\le\VV_{s}(y)$ for all $s>0$ and $y\in\RR^{n}$,
we see that the function 
\[
\Phi(s,y)=\VV_{s}(y)-\ell_{s}^{(z)}(y)
\]
 attains a minimum at $(t,x)$. Therefore 
\[
\nabla\VV_{t}(x)=\nabla\ell_{t}^{(z)}(x)=\nabla V_{t}(z),
\]
 as well as 
\begin{align}
\partial_{t}\VV_{t}(x) & =\partial_{t}\ell_{t}^{(z)}(x)=\partial_{t}V_{t}(z)+\left\langle \nabla\partial_{t}V_{t}(z),x-z\right\rangle \nonumber \\
 & =LV_{t}(z)+\left\langle \nabla\left(LV_{t}\right)(z),x-z\right\rangle -\left(1+\partial_{x-z}\right)\left(\left\langle A\nabla V_{t},\nabla V_{t}\right\rangle \right)(z),\label{eq:VV-time-der}
\end{align}
 where we used (\ref{eq:L-for-V}) in the last equation. To compute
the last term, note that the function 
\[
\Psi(w)=\ell_{t}^{(w)}(x)=V_{t}(w)+\left\langle \nabla V_{t}(w),x-w\right\rangle 
\]
 attains its maximum on $\overline{B}$ at the point $z\in\partial B$.
Therefore $\partial_{v}\Psi(z)=0$ for every $v\perp z$. Equivalently
\begin{align*}
0 & =A(z)\cdot\left(\nabla\Psi\right)(z)=A(z)\cdot\left(\nabla V_{t}(z)+\nabla^{2}V_{t}(z)\cdot(x-z)-\nabla V_{t}(z)\right)\\
 & =A(z)\cdot\nabla^{2}V_{t}(z)\cdot(x-z).
\end{align*}
Writing $y\in\RR^{n}$ for the spatial variable, and suppressing it
as the argument of all functions, we have 
\begin{align*}
\partial_{x-z}\left\langle A\nabla V_{t},\nabla V_{t}\right\rangle  & =\partial_{x-z}\left(\left|\nabla V_{t}\right|^{2}-\left\langle \nabla V_{t},y\right\rangle ^{2}\right)\\
 & =2\left\langle \nabla^{2}V_{t}\cdot\left(x-z\right),\nabla V_{t}\right\rangle -2\left\langle \nabla V_{t},y\right\rangle \left(\left\langle \nabla^{2}V_{t}\cdot(x-z),y\right\rangle +\left\langle \nabla V_{t},x-z\right\rangle \right)\\
 & =2\left\langle A\nabla^{2}V_{t}\cdot(x-z),\nabla V_{t}\right\rangle -2\left\langle \nabla V_{t},y\right\rangle \left\langle \nabla V_{t},x-z\right\rangle .
\end{align*}
 The first term vanishes at $y=z$, and using this in (\ref{eq:VV-time-der})
we obtain 
\begin{align*}
\partial_{t}\VV_{t}(x) & =LV_{t}(z)+\left\langle \nabla\left(LV_{t}\right)(z),x-z\right\rangle -\left\langle A(z)\nabla V_{t}(z),\nabla V_{t}(z)\right\rangle +2\left\langle \nabla V_{t}(z),z\right\rangle \left\langle \nabla V_{t}(z),x-z\right\rangle \\
 & =LV_{t}(z)+\left\langle \nabla\left(LV_{t}\right)(z),x-z\right\rangle -\left\langle A(x)\nabla V_{t}(z),\nabla V_{t}(z)\right\rangle -\left\langle \nabla V_{t}(z),x-z\right\rangle ^{2},
\end{align*}
 where the second equality is just an algebraic manipulation. Since
$\nabla\VV_{t}(x)=\nabla V_{t}(z)$, we have the identity 
\[
\partial_{t}\VV_{t}(x)+\left\langle A(x)\nabla\VV_{t}(x),\nabla\VV_{t}(x)\right\rangle =\left(\left(1+\partial_{x-z}\right)LV_{t}\right)(z)-\left\langle \nabla V_{t}(z),x-z\right\rangle ^{2}.
\]
 Since the last term is non-positive, we see that in order to prove
(\ref{eq:VV-subsolution}) it is enough to show that 
\[
\left(\left(1+\partial_{x-z}\right)LV_{t}\right)(z)\le\left(L\VV_{t}\right)(x).
\]

To show this, let us write again $L_{\beta}$ for $L$, so we can
use the commutation relation (\ref{eq:L-commute}) 
\begin{equation}
\left(\partial_{x-z}L_{\beta}V_{t}\right)(z)=L_{\beta+1}\left(\partial_{x-z}V_{t}\right)(z)-a\left(\partial_{x-z}V_{t}\right)(z).\label{eq:L-commute-2}
\end{equation}
Note that the function 
\[
\Lambda(w)=\ell_{t}^{(w)}(w+x-z)-\VV_{t}(w+x-z)=\left(V_{t}+\partial_{x-z}V_{t}\right)(w)-\VV_{t}(w+x-z)
\]
satisfies $\Lambda\le0$ on $\overline{B}$ and $\Lambda(z)=0$. We
claim that it follows that $\left(L_{\beta+1}\Lambda\right)(z)\le0$.
Indeed, for $w\in\partial B$ the matrix $A(w)$ is the orthogonal
projection to $w^{\perp}$, and therefore 
\begin{align*}
\left(L_{\beta+1}\Lambda\right)(z) & =\tr\big(A(z)\nabla^{2}\Lambda(z)\big)-(a+2)\langle z,\nabla\Lambda(z)\rangle\\
 & =\left(\Delta_{\partial B}\Lambda\right)(z)+(n-1)\left\langle \nabla\Lambda(z),z\right\rangle -(a+2)\left\langle \nabla\Lambda(z),z\right\rangle \\
 & =\left(\Delta_{\partial B}\Lambda\right)(z)-(2\beta+4)\left\langle \nabla\Lambda(z),z\right\rangle .
\end{align*}
 Here $\Delta_{\partial B}\Lambda$ denotes the spherical Laplacian,
and the formula we used for it is classical (see e.g. \cite[Lemma 1.4.1]{DaiXuApproximation2013}).
Now since $z$ is a maximum point on $\partial B$ we have $\left(\Delta_{\partial B}\Lambda\right)(z)\le0$,
and since $\Lambda(\lambda z)\le\Lambda(z)$ for all $0\le\lambda\le1$
we have $\left\langle \nabla\Lambda(z),z\right\rangle \ge0$ -- these
facts only require $\Lambda$ to have a second-order Taylor expansion
at the point $z$, which it does by our assumption on the point $(t,x)$.
The claim then follows. 

However, computing $L_{\beta+1}\Lambda$ explicitly we have 
\[
\left(L_{\beta+1}\Lambda\right)(z)=\left(L_{\beta+1}V_{t}\right)(z)+L_{\beta+1}\left(\partial_{x-z}V_{t}\right)(z)-\left(\tr\left(A(z)\nabla^{2}\VV_{t}(x)\right)-(a+2)\left\langle \nabla\VV_{t}(x),z\right\rangle \right).
\]
 Since $\VV_{t}$ is affine on the interval $[z,x]$ and $\ensuremath{\nabla^{2}\VV_{t}(x)}$
is positive semidefinite we know that $\nabla^{2}\VV_{t}(x)\cdot(x-z)=0.$
Hence 
\[
\left\langle \nabla^{2}\VV_{t}(x)z,z\right\rangle =\left\langle \nabla^{2}\VV_{t}(x)x,z\right\rangle =\left\langle \nabla^{2}\VV_{t}(x)z,x\right\rangle =\left\langle \nabla^{2}\VV_{t}(x)x,x\right\rangle .
\]
This implies that 
\begin{align*}
\tr\left(A(z)\nabla^{2}\VV_{t}(x)\right)-(a+2)\left\langle \nabla\VV_{t}(x),z\right\rangle  & =\tr\left(A(x)\nabla^{2}\VV_{t}(x)\right)-(a+2)\left\langle \nabla\VV_{t}(x),z\right\rangle \\
 & =L_{\beta}\VV_{t}(x)+a\left\langle \nabla\VV_{t}(x),x\right\rangle -(a+2)\left\langle \nabla\VV_{t}(x),z\right\rangle \\
 & =L_{\beta}\VV_{t}(x)+a\left\langle \nabla V_{t}(z),x-z\right\rangle -2\left\langle \nabla V_{t}(z),z\right\rangle ,
\end{align*}
 where we also used the fact that $\nabla\VV_{t}(x)=\nabla V_{t}(z)$.
On the other hand by (\ref{eq:L-commute-2}) we have 
\begin{align*}
\left(L_{\beta+1}V_{t}\right)(z)+L_{\beta+1}\left(\partial_{x-z}V_{t}\right)(z) & =L_{\beta}V_{t}(z)-2\left\langle \nabla V_{t}(z),z\right\rangle +\left(\partial_{x-z}L_{\beta}V_{t}\right)(z)+a\left(\partial_{x-z}V_{t}\right)(z)\\
 & =\left((1+\partial_{x-z})L_{\beta}V_{t}\right)(z)-2\left\langle \nabla V_{t}(z),z\right\rangle +a\left\langle \nabla V_{t}(z),x-z\right\rangle .
\end{align*}
 We therefore have 
\[
0\ge\left(L_{\beta+1}\Lambda\right)(z)=\left((1+\partial_{x-z})L_{\beta}V_{t}\right)(z)-L_{\beta}\VV_{t}(x),
\]
 which completes the proof of (\ref{eq:VV-subsolution}) for regular
points. 

It remains to prove (\ref{eq:VV-subsolution}) in the sense of distributions.
Fix $t>0$. Since $\VV_{t}$ is convex, its distributional Hessian
$D^{2}\VV_{t}$ is a positive semidefinite matrix-valued measure.
Its decomposition with respect to Lebesgue measure is
\[
D^{2}\VV_{t}=\nabla^{2}\VV_{t}\,\dd x+(D^{2}\VV_{t})_{\mathrm{s}},
\]
 where $\nabla^{2}\VV_{t}(x)$ is the Hessian in the second-order
expansion used above. Since $\VV$ is locally Lipschitz in space and
time, all first derivatives in (\ref{eq:VV-subsolution}) are locally
bounded functions. The computation at regular points gives the desired
inequality for the absolutely continuous part. We must therefore show
that $\tr\big(A(D^{2}\VV_{t})_{\mathrm{s}}\big)\ge0$. In fact, we
will show that $\tr(AD^{2}\VV_{t})\ge0$ as a measure on all of $\RR^{n}$.

Choose a dense sequence $(z_{i})_{i\ge1}$ in $\overline{B}$, write
$\ell_{i}=\ell_{t}^{(z_{i})}$, and let $U_{m}=\max_{1\le i\le m}\ell_{i}$.
Note that $U_{m}\uparrow\VV_{t}$ locally uniformly, say by Dini's
theorem. For fixed $m$, discard duplicate planes and then any plane
which is nowhere the unique maximizer. This leaves $U_{m}$ unchanged,
since off the finitely many hyperplanes where two distinct planes
agree the maximizer is unique. For each remaining index $i$ put
\[
C_{i}=\{x\in\RR^{n}:\ell_{i}(x)=U_{m}(x)\}.
\]
 These are closed polyhedra with disjoint interiors, and $\nabla U_{m}=\nabla\ell_{i}$
in the interior of $C_{i}$.

Suppose $C_{i}\cap C_{j}$ has dimension $n-1$. It lies in the hyperplane
where $\ell_{i}=\ell_{j}$, whose unit normal pointing from $C_{j}$
into $C_{i}$ is
\[
\nu_{ij}=\frac{\nabla\ell_{i}-\nabla\ell_{j}}{|\nabla\ell_{i}-\nabla\ell_{j}|}.
\]
 This hyperplane meets $\overline{B}$. Indeed, the supporting plane
inequalities at the two base points give
\[
(\ell_{i}-\ell_{j})(z_{i})=V_{t}(z_{i})-\ell_{j}(z_{i})\ge0,\qquad(\ell_{i}-\ell_{j})(z_{j})=\ell_{i}(z_{j})-V_{t}(z_{j})\le0.
\]
 Thus $\ell_{i}(y)=\ell_{j}(y)$ for some $y\in[z_{i},z_{j}]\subset\overline{B}$.
For every $x\in C_{i}\cap C_{j}$ the affine function $\ell_{i}-\ell_{j}$
vanishes at both $x$ and $y$, so $\langle x-y,\nu_{ij}\rangle=0$.
In particular,
\[
\langle A(x)\nu_{ij},\nu_{ij}\rangle=1-\langle x,\nu_{ij}\rangle^{2}=1-\langle y,\nu_{ij}\rangle^{2}\ge0.
\]

We now compute $D^{2}U_{m}$. For $1\le k,l\le n$ and $\varphi\in C_{c}^{\infty}(\RR^{n})$,
integrating by parts twice on each $C_{i}$ gives
\begin{align*}
\langle D_{kl}U_{m},\varphi\rangle & =\sum_{i}\int_{C_{i}}\ell_{i}\cdot\partial_{kl}\varphi\dd x=-\sum_{i}\partial_{k}\ell_{i}\int_{C_{i}}\partial_{l}\varphi\dd x\\
 & =\sum_{i<j}(\partial_{k}\ell_{i}-\partial_{k}\ell_{j})(\nu_{ij})_{l}\int_{C_{i}\cap C_{j}}\varphi\dd\mathcal{H}^{n-1}.
\end{align*}
Here and below the sum over $i<j$ is over pairs with $\dim(C_{i}\cap C_{j})=n-1$,
and $\mathcal{H}^{n-1}$ denotes surface measure. The sign follows
because the outward normals of $C_{i}$ and $C_{j}$ on their common
boundary are $-\nu_{ij}$ and $\nu_{ij}$, respectively. Note that
in the first integration by parts every boundary integral on $C_{i}\cap C_{j}$
appears twice with opposite signs and thus cancels, but this is not
the case for the second integration by parts. Taking $A_{kl}\varphi$
as the test function and summing in $k,l$ therefore gives, for $\varphi\ge0$,
\[
\big\langle\tr(AD^{2}U_{m}),\varphi\big\rangle=\sum_{i<j}|\nabla\ell_{i}-\nabla\ell_{j}|\int_{C_{i}\cap C_{j}}\varphi(x)\langle A(x)\nu_{ij},\nu_{ij}\rangle\dd\mathcal{H}^{n-1}(x)\ge0.
\]
 Since $U_{m}\to\VV_{t}$ locally uniformly, we may pass to the limit
and conclude that $\tr(AD^{2}\VV_{t})$ is a nonnegative measure.
Its singular part $\tr\big(A(D^{2}\VV_{t})_{\mathrm{s}}\big)$ is
therefore nonnegative as well, including on $\partial B$.

For almost every $t>0$, the computation at regular points gives (\ref{eq:VV-subsolution})
for the absolutely continuous part in $x$. Adding the singular part
just computed gives the inequality as measures in $x$. Testing against
$\varphi(t,\cdot)$ and integrating in $t$, for any nonnegative $\varphi\in C_{c}^{\infty}((0,\infty)\times\RR^{n})$,
gives (\ref{eq:VV-subsolution}) as distributions. Finally, since
$\overline{h}_{t}=e^{-\VV_{t}}$, we may compute using the product
rule that 
\[
(\partial_{t}-L)\overline{h}_{t}=\overline{h}_{t}\big(L\VV_{t}-\partial_{t}\VV_{t}-\langle A\nabla\VV_{t},\nabla\VV_{t}\rangle\big)\ge0
\]
as measures. This proves (\ref{eq:extended-supersolution}), with
equality on $(0,\infty)\times B$ since $\overline{h}_{t}=h_{t}$
there.
\end{proof}

\section{The weighted Santaló inequality}\label{sec:main-ineq}

In this section we prove Theorems \ref{thm:main-func} and \ref{thm:main-santalo}.
Let $\mu$ be an even, log-concave measure on $\RR^{n}$, and write
$\frac{\dd\mu}{\dd x}=h_{0}=e^{-V_{0}}$. 

We consider the operator $Lf=\div(A\nabla f)-p\langle x,\nabla f\rangle$
(i.e. we take $\beta=\frac{p}{2}$), and consider the functions $h_{t}=e^{-V_{t}}$,
which solve the equation $\partial_{t}h_{t}=Lh_{t}$ on $\overline{B}$.
We extend every $V_{t}$ to a function $\VV_{t}$ on $\RR^{n}$ as
in Proposition \ref{prop:extension}. 

Intuitively, we now want to argue as in the proof of Theorem \ref{thm:main-contraction}.
If every $\VV_{t}$ were a smooth function, we would construct the
flow $\left\{ S_{t}\right\} _{t\ge0}$ which solves the equation 
\[
\partial_{t}(S_{t}x)=A(S_{t}x)\nabla\overline{V}_{t}(S_{t}x),\quad S_{0}x=x.
\]

Since every $\overline{h}_{t}=e^{-\VV_{t}}$ satisfies $\partial_{t}\overline{h}_{t}\ge L\overline{h}_{t}$,
it would follow in exactly the same way as in Section \ref{sec:contraction}
that 
\[
(S_{t})_{\sharp}\big(\omega^{p}\overline{h}_{0}\dd x\big)\le\omega^{p}\overline{h}_{t}\dd x,
\]
 where we recall that $\omega(x)=\sqrt{\big|1-|x|^{2}\big|}.$ However,
$\VV_{t}$ is not necessarily smooth, and $\partial_{t}\overline{h}_{t}\ge L\overline{h}_{t}$
holds only in the sense of distributions. We therefore need the following
technical lemma, which guarantees that the same flow can be constructed
without smoothness. 
\begin{lem}
\label{lem:weighted-transport}Let $T>0$ and let $V:[0,T]\times\RR^{n}\to\RR$
be locally Lipschitz, with $V_{t}$ even and convex for every $t$.
Assume that $h_{t}=e^{-V_{t}}$ satisfies $\partial_{t}h_{t}\ge Lh_{t}$
in distributions. For every $R>1$, write $B_{R}=\{x:|x|<R\}$. Then
there is a symmetric Borel set $E\subset B_{R}\setminus\partial B$
of full Lebesgue measure in $B_{R}$ and, for every $t\in[0,T]$,
an odd injective Borel map $S_{t}:E\to B_{R}$ with the following
properties:
\begin{enumerate}
\item For every $x\in E$, the curve $t\mapsto S_{t}x$ is absolutely continuous,
$S_{0}x=x$, and for almost every $t\in[0,T]$ the function $V_{t}$
is differentiable at $S_{t}x$ and
\[
\partial_{t}(S_{t}x)=A(S_{t}x)\nabla V_{t}(S_{t}x).
\]
\item For every $t\in[0,T]$,
\begin{equation}
(S_{t})_{\sharp}\big(\mathbf{1}_{B_{R}}\omega^{p}h_{0}\dd x\big)\le\omega^{p}h_{t}\dd x.\label{eq:weighted-transport}
\end{equation}
\end{enumerate}
\end{lem}

\begin{proof}
Write $\rho_{t}=\omega^{p}h_{t}$ and $b_{t}=A\nabla V_{t}$, setting
$b_{t}=0$ where $V_{t}$ is not differentiable. For a compact set
$K$, take $0\le\eta\in C_{c}^{\infty}(\RR^{n})$ equal to one on
$K$. Since $D^{2}V_{t}$ is positive semidefinite, its variation
on $K$ is bounded by
\[
(\Delta V_{t})(K)\le\int\eta\,\dd(\Delta V_{t})=\int V_{t}\Delta\eta\,\dd x\le\sup_{[0,T]\times\operatorname{supp}\eta}|V_{t}|\int|\Delta\eta|\,\dd x.
\]
 The measures $D_{k}b_{t}=(\partial_{k}A)\nabla V_{t}\,\dd x+AD_{k}\nabla V_{t}$
and $D_{k}(h_{t}b_{t})=h_{t}D_{k}b_{t}+b_{t}\partial_{k}h_{t}\,\dd x$
therefore have locally bounded total variation uniformly in $t$.

Take a smooth radial cutoff $\chi(x)=\chi_{0}(|x|)$ equal to one
on $B_{R}$ and zero outside $B_{R+1}$, with $\chi_{0}'\le0$. Put
$u_{t}=\chi\rho_{t}$. Since $\rho_{t}b_{t}=-\omega^{p}A\nabla h_{t}$
and, for $|x|\ne1$,
\[
A(x)\nabla(\omega^{p})(x)=-\frac{p\omega(x)^{p}}{1-|x|^{2}}A(x)x=-p\omega(x)^{p}x,
\]
 we obtain
\begin{align*}
\partial_{t}u_{t}+\div(u_{t}b_{t}) & =\chi\omega^{p}\big(\partial_{t}h_{t}-\div(A\nabla h_{t})\big)-\chi\langle A\nabla(\omega^{p}),\nabla h_{t}\rangle+\rho_{t}\langle b_{t},\nabla\chi\rangle\\
 & =\chi\omega^{p}(\partial_{t}h_{t}-Lh_{t})+\rho_{t}\langle b_{t},\nabla\chi\rangle\ge0.
\end{align*}
 The product rule holds across $\partial B$ by smooth approximation
of $\omega^{p}$ locally uniformly and in $W_{\mathrm{loc}}^{1,1}$.
Indeed, its gradient is $O(\big||x|-1\big|^{p/2-1})$ near the sphere,
$A\nabla h_{t}=-h_{t}b_{t}$ is locally bounded and its divergence
is a measure. For the last sign, convexity and evenness give $\langle x,\nabla V_{t}(x)\rangle\ge V_{t}(x)-V_{t}(0)\ge0$.
Thus for $|x|>1$ we have $\langle x,b_{t}(x)\rangle=(1-|x|^{2})\langle x,\nabla V_{t}(x)\rangle\le0$
at differentiability points and $b_{t}(x)=0$ elsewhere. On the support
of $\nabla\chi$ we have $|x|\ge R>1$, hence
\[
\langle b_{t}(x),\nabla\chi(x)\rangle=\frac{\chi_{0}'(|x|)}{|x|}\langle x,b_{t}(x)\rangle\ge0.
\]

Multiply $b_{t}$ by a nonnegative smooth radial cutoff equal to one
on $B_{R+1}$ to make it bounded, and set it equal to zero outside
$[0,T]$. Extend $u_{t}$ by $u_{0}$ on $(-1,0)$, by $u_{T}$ on
$(T,T+1)$, and by zero elsewhere. Since $u_{t}$ is continuous at
$0,T$, the source outside $(0,T)$ is precisely
\[
\delta_{-1}\otimes u_{0}\,\dd x-\delta_{T+1}\otimes u_{T}\,\dd x.
\]
 The resulting source is finite by the variation estimate above and
the compact support of $u$. By Proposition 6.3 and Definition 6.1
of \cite{AmbrosioEtAlNonbranching2026}, $u$ is represented by a
measure on integral curves $\gamma$ of $b$. Their starting and ending
laws are the positive and negative parts of the source. In particular
almost every curve ends at $T+1$, and the curves starting at $-1$
in $B_{R}$ have initial law $\mathbf{1}_{B_{R}}\rho_{0}\,\dd x$.

Let $\pi$ be the average of this representation and its reflection
$\gamma\mapsto-\gamma$, which represents the same $u$ since $u$
is even and $b$ is odd. By the non-branching theorem of Bianchini
and Bonicatto \cite{BianchiniBonicattoUniqueness2020}, in the form
of \cite[Theorem 6.5]{AmbrosioEtAlNonbranching2026}, the average
is concentrated on a Borel family in which curves meeting at an interior
time agree throughout their common open interval. Intersect this family
with its reflection, and let $\Gamma$ consist of its curves starting
at $-1$ in $B_{R}\setminus\partial B$ and ending at $T+1$. They
are constant until time zero. On $\Gamma$ evaluation at each $t\in[0,T]$
is injective. Evaluation at zero therefore has a Borel inverse on
its image $E$ by the Lusin--Souslin theorem, and $S_{t}(\gamma(0))=\gamma(t)$
defines an odd Borel injection on $E$. Since $\rho_{0}>0$ off $\partial B$,
the initial law gives $|B_{R}\setminus E|=0$. Moreover, $(|\gamma|^{2})'=2\langle\gamma,b_{t}(\gamma)\rangle\le0$
whenever $|\gamma|>1$, almost everywhere, since the velocity cutoff
is nonnegative. Thus $|\gamma(t)|\le\max(1,|\gamma(0)|)<R$, so the
retained curves solve the original ODE.

For every nonnegative $\phi\in C_{c}(\RR^{n})$ the marginal formula
in Definition 6.1 gives, for almost every $t\in[0,T]$,
\begin{equation}
\int_{E}\phi(S_{t}x)\rho_{0}(x)\,\dd x=\int_{\Gamma}\phi(\gamma(t))\,\dd\pi(\gamma)\le\int_{\{\gamma:t\in I_{\gamma}\}}\phi(\gamma(t))\,\dd\pi(\gamma)=\int\phi\,u_{t}\,\dd x.\label{eq:localized-transport}
\end{equation}
 Here $I_{\gamma}$ denotes the open time interval of $\gamma$. The
first and last integrals are continuous in $t$ by dominated convergence.
Since $u_{t}\le\rho_{t}$, this gives (\ref{eq:weighted-transport})
for every $t$. Finally, if $N_{t}$ is the set where $V_{t}$ is
not differentiable, then
\[
\int_{E}\int_{0}^{T}\mathbf{1}_{N_{t}}(S_{t}x)\,\dd t\,\rho_{0}(x)\,\dd x\le\int_{0}^{T}\int_{N_{t}}\rho_{t}(y)\,\dd y\,\dd t=0.
\]
 Removing the exceptional initial points and their reflections from
$E$ proves the asserted differential equation.
\end{proof}
We are finally ready to prove Theorem \ref{thm:main-func}. 
\begin{proof}[Proof of Theorem \ref{thm:main-func}]
 Write $\frac{\dd\mu}{\dd x}=h_{0}=e^{-V_{0}}$ and fix $f,g:\RR^{n}\to[0,\infty)$
as in the theorem. By truncating the functions and using the monotone
convergence theorem we may assume $f$ and $g$ are bounded, and are
supported on $B_{R}$ for some $R>1$. By a standard approximation
argument as in Theorem \ref{thm:main-contraction} we may also assume
$V_{0}$ is finite and smooth. As in Section \ref{sec:contraction},
we construct $\left\{ h_{t}\right\} _{t\ge0}$ by solving $\partial_{t}h_{t}=Lh_{t}$
on $\overline{B}$, with $\beta=\frac{p}{2}$. Every $V_{t}=-\log h_{t}$
is smooth and convex on $\overline{B}$, and we extend it to $\VV_{t}$
on all of $\RR^{n}$ as in Proposition \ref{prop:extension}. We write
as usual $\overline{h}_{t}=e^{-\VV_{t}}$. 

We can now fix $T>1$ and apply Lemma \ref{lem:weighted-transport}
to $\overline{V}_{t}$ on $[0,T]$ to construct the flow $\left\{ S_{t}\right\} _{0\le t\le T}$,
defined on a set $E\subseteq B_{R}$ of full measure. 

Recall from Section \ref{sec:proof-sketch} the notation 
\[
K(x,y)=\frac{1-\left\langle x,y\right\rangle }{\omega(x)\omega(y)}=\frac{1-\left\langle x,y\right\rangle }{\sqrt{\big|1-|x|^{2}\big|}\cdot\sqrt{\big|1-|y|^{2}\big|}}.
\]
Given $x\in E$ with $\left|x\right|\ne1$, the same computation as
in (\ref{eq:diff-distance}) and (\ref{eq:diff-dist-integrated})
gives 
\begin{equation}
1-\left|S_{t}x\right|^{2}=\left(1-\left|x\right|^{2}\right)\exp\left(-2\int_{0}^{t}\left\langle \nabla\VV_{s}(S_{s}x),S_{s}x\right\rangle \dd s\right),\label{eq:dist-for-VV}
\end{equation}
which shows that $\left|S_{t}x\right|\ne1$ for all $t\in[0,T]$.
Therefore, if $x,y\in E$ and $\left|x\right|,\left|y\right|\ne1$
then $K\left(S_{t}x,S_{t}y\right)$ is well-defined for all $t\in[0,T]$.
The same computation as in (\ref{eq:diff-hyp-dist}) shows that for
almost all $t\in(0,T)$ we have
\[
\frac{\dd}{\dd t}K\left(S_{t}x,S_{t}y\right)=\frac{\left\langle \nabla\VV_{t}\left(S_{t}x\right)-\nabla\VV_{t}\left(S_{t}y\right),S_{t}x-S_{t}y\right\rangle }{\omega\left(S_{t}x\right)\omega\left(S_{t}y\right)}\ge0,
\]
 where we are using the convexity of $\VV_{t}$ for the inequality.
Since these curves are absolutely continuous, it follows that $t\mapsto K\left(S_{t}x,S_{t}y\right)$
is non-decreasing.

We now define functions $F_{T},G_{T}:\RR^{n}\to[0,\infty)$ by setting
\[
F_{T}(z)=\begin{cases}
\frac{\omega(z)^{p}}{\omega(x)^{p}}f(x) & z=S_{T}x\text{ for }x\in E\\
0 & \text{otherwise, }
\end{cases}
\]
 and similarly for $G_{T}$. The functions $F_{T}$ and $G_{T}$ are
even since $S_{T}$ is odd, and for all $x,y\in E$ we have
\[
\frac{F_{T}\left(S_{T}x\right)G_{T}\left(S_{T}y\right)}{\omega(S_{T}x)^{p}\omega(S_{T}y)^{p}}=\frac{f(x)g(y)}{\omega(x)^{p}\omega(y)^{p}}\le K(x,y)_{+}^{p}\le K\left(S_{T}x,S_{T}y\right)_{+}^{p}.
\]
This means that for $z=S_{T}x$ and $w=S_{T}y$ we have 
\begin{equation}
F_{T}(z)G_{T}(w)\le\left(1-\left\langle z,w\right\rangle \right)_{+}^{p}.\label{eq:FG_T-ineq}
\end{equation}
 The same is clearly true if $z$ or $w$ are not in $S_{T}(E)$,
since in this case the left hand side of (\ref{eq:FG_T-ineq}) is
$0$. 

Recall that in our notation $V_{0}=-\log\left(\frac{\dd\mu}{\dd x}\right)$,
while $\VV_{0}$ is the smallest convex extension of $\left.V_{0}\right|_{\overline{B}}$
to $\RR^{n}$. We therefore have $\VV_{0}=V_{0}$ on $\overline{B}$,
and $\overline{V}_{0}\le V_{0}$ in general. Therefore $\overline{h}_{0}=e^{-\VV_{0}}\ge e^{-V_{0}}=h_{0}$,
and 
\[
\int f\dd\mu=\int fh_{0}\le\int f\overline{h}_{0}=\int_{E}\frac{F_{T}(S_{T}x)}{\omega\left(S_{T}x\right)^{p}}\left.\omega(x)\right.^{p}\overline{h}_{0}(x)\le\int F_{T}\overline{h}_{T},
\]
 where we used (\ref{eq:weighted-transport}). The same is of course
true for $\int g\dd\mu$. Moreover, every $\overline{h}_{T}$ is even
and log-concave, and therefore $\overline{h}_{T}\le\overline{h}_{T}(0)=h_{T}(0)$.
We may therefore use (\ref{eq:FG_T-ineq}) and apply the unweighted
case of Theorem \ref{thm:main-func}, which follows from \cite[Proposition 3]{FradeliziMeyerFunctional2007}:
\begin{equation}
\int f\dd\mu\cdot\int g\dd\mu\le\int F_{T}\overline{h}_{T}\cdot\int G_{T}\overline{h}_{T}\le h_{T}(0)^{2}\int F_{T}\int G_{T}\le h_{T}(0)^{2}\cdot\left(\int w_{p}\right)^{2}.\label{eq:result-santalo}
\end{equation}
 By Lemma \ref{lem:jacobi-linear} we have 
\[
\lim_{T\to\infty}h_{T}(0)=\int_{B}h_{0}\dd\gamma_{p/2}=\frac{\int_{B}w_{p}h_{0}\dd x}{\int_{B}w_{p}\dd x}=\frac{\int w_{p}\dd\mu}{\int_{B}w_{p}\dd x},
\]
 so letting $T\to\infty$ in (\ref{eq:result-santalo}) proves the
theorem. 
\end{proof}
From Theorem \ref{thm:main-func} we immediately derive Theorem \ref{thm:main-santalo}: 
\begin{proof}[Proof of Theorem \ref{thm:main-santalo}]
For a symmetric convex body $K$ and $p>0$, take
\[
f_{p}(x)=\left(1-\nn x_{K}^{2}\right)_{+}^{p/2},\qquad g_{p}(y)=\left(1-\nn y_{K^{\circ}}^{2}\right)_{+}^{p/2}.
\]
 To check (\ref{eq:main-cond}), write $a=\nn x_{K}$ and $b=\nn y_{K^{\circ}}$.
If $a\ge1$ or $b\ge1$ there is nothing to prove. Otherwise, by Cauchy--Schwarz
we have 
\[
ab+\sqrt{1-a^{2}}\sqrt{1-b^{2}}\le\sqrt{a^{2}+(1-a^{2})}\sqrt{b^{2}+(1-b^{2})}=1,
\]
 and therefore 
\[
f_{p}(x)g_{p}(y)=\left(\sqrt{1-a^{2}}\sqrt{1-b^{2}}\right)^{p}\le\left(1-ab\right)^{p}\le\left(1-\left\langle x,y\right\rangle \right)^{p}.
\]
By Theorem \ref{thm:main-func} we conclude that $\int f_{p}\dd\mu\cdot\int g_{p}\dd\mu\le\left(\int w_{p}\dd\mu\right)^{2}$.

However, as $p\to0^{+}$ we have $f_{p}\to\oo_{\inte K}$, $g_{p}\to\oo_{\inte K^{\circ}}$
and $w_{p}\to\oo_{\inte B}$. Therefore letting $p\to0^{+}$ and using
monotone convergence proves the claim.
\end{proof}
\bibliographystyle{plain}
\bibliography{citations}

\end{document}